\documentclass[reqno]{amsart}
\usepackage[utf8]{inputenc}
\usepackage[T1]{fontenc}
\usepackage{lmodern}
\usepackage{amsmath,amssymb,amsthm}
\usepackage{enumitem}
\usepackage{cite}
\usepackage[hidelinks]{hyperref}
\numberwithin{equation}{section}

\theoremstyle{plain}
\newtheorem{theorem}{Theorem}[section]
\newtheorem{lemma}[theorem]{Lemma}
\newtheorem{proposition}[theorem]{Proposition}
\newtheorem{corollary}[theorem]{Corollary}
\theoremstyle{definition}

\begin{document}

\title[Continuous-time systems for dioecious and multi-locus populations]{Continuous-time dynamical systems corresponding to dioecious and multi-locus populations}

\author[A.~M.~Diyorov]{Abduqahhor M. Diyorov}
\address{Samarkand State University, Universitet blvd.~15, Samarkand, 140104, Uzbekistan}
\email{a\_diyorov@samdu.uz}

\subjclass[2020]{Primary 37N25; Secondary 34A34, 34D05, 92D10, 92D25}
\keywords{quadratic stochastic operator, continuous-time dynamical system, dioecious population, fixed point, limit point, linkage equilibrium}

\begin{abstract}
In this paper we study continuous-time dynamical systems corresponding to three nonlinear evolution operators of population genetics. These are the rational evolution operator of a dioecious population, the quadratic stochastic operator (QSO) of a two-locus system, and a six-parameter QSO on the 6-dimensional simplex. The last operator contains the operator of a three-locus system as a particular case. We pass from each operator $V$ to the continuous-time system $dx/dt=V(x)-x$. In this system the change of a state over one generation becomes its rate of change, so the continuous-time system has the same fixed points as the discrete one. For the rational operator with strictly positive parameters we show that every solution is defined for all time and stays in the square. We also find the types of the fixed points and, in two symmetric cases, give the limit of each trajectory. For the multi-locus systems we find the set of all fixed points (a continuum set) and show that each system splits into uncountably many linear systems. Using this, for any initial point we find the limit of its trajectory explicitly and show that the population goes to linkage equilibrium exponentially fast. Finally, we compare the results with the discrete-time case. The fixed points and the limit points are the same. However, the rate of convergence and the conditions on the parameters may be different, and for the rational operator the sets of initial points attracted to a given fixed point may also be different.
\end{abstract}

\maketitle

\section*{Introduction}

It is well known that a quadratic stochastic operator (QSO), which maps a simplex to itself, serves as an evolution operator in population dynamics (see \cite{b5,b6,b7}). Recall that the $(m-1)$-dimensional simplex is defined as
\[
  S^{m-1}=\Bigl\{x=(x_1,\dots,x_m)\in\mathbb{R}^m:\ x_i\ge 0,\ \sum_{i=1}^m x_i=1\Bigr\},
\]
and a QSO $V\colon S^{m-1}\to S^{m-1}$ is defined by
\[
  V\colon\ x'_k=\sum_{i,j=1}^m P_{ij,k}x_ix_j,\qquad P_{ij,k}\ge 0,\quad \sum_{k=1}^m P_{ij,k}=1.
\]
Here a point $x\in S^{m-1}$ is a state of the population (the frequencies of genotypes or gametes), and $x'=V(x)$ is its state in the next generation. Trajectories, fixed points and limit points of QSOs have been studied by many authors because of their role in models of biological evolution (see \cite{b6,b7} and the references therein).

Recently, in \cite{b2,b8}, a new class of QSOs corresponding to multi-locus genetic systems was introduced. For such an operator the simplex is a union of uncountably many invariant sets, and on each of these sets the operator is linear. In this direction the discrete-time dynamics of several evolution operators was studied. In \cite{b1} a six-parameter rational evolution operator of a dioecious population, which maps the square $[0,1]^2$ to itself, was considered; all its fixed points were found and, under some conditions on the parameters, the limit points of trajectories were given. In \cite{b2} the evolution operator of the frequencies of gametes in a two-locus system was studied, and the set of all limit points was described. In \cite{b3}, following \cite[p.~68]{b5}, a three-locus system on the 4-dimensional simplex $S^4$ was studied, and in \cite{b4}, by the methods of \cite{b8}, a six-parameter QSO on the 6-dimensional simplex $S^6$ was studied. For $x_5=x_6=0$ the last operator reduces to the operator of the three-locus system.

In all these works the generations are discrete and non-overlapping, i.e., the state of the population is changed by the rule $x^{(n+1)}=V(x^{(n)})$. If the generations overlap, then it is natural to consider instead the continuous-time system $\frac{dx}{dt}=V(x)-x$ \cite{b9}. In this system the change of the state over one generation becomes the rate of change; therefore, the continuous-time system has the same fixed points as the discrete one. For such systems one can use the methods of the theory of ordinary differential equations and dynamical systems \cite{b10,b11}. Note that continuous-time analogues of QSOs were also studied before; for example, in \cite{b13} a continuous-time analogue of a class of strictly non-Volterra QSOs was studied qualitatively.

In this paper we study the continuous-time analogues of the operators mentioned above and compare the results with the discrete-time case. The paper is organized as follows. In Section~\ref{sec:1} we consider the rational operator of a dioecious population from \cite{b1}. For strictly positive parameters we show that each solution exists for all $t\ge 0$, is unique and stays in the square, find the types of the fixed points, and in two symmetric cases give the limit of every trajectory. In Section~\ref{sec:2} we study the two-locus system from \cite{b2}. Using invariant sets, we reduce the system to a linear one and find its solution explicitly; in particular, the population goes to linkage equilibrium exponentially fast. In Section~\ref{sec:4} we study the six-parameter QSO from \cite{b4}. We find the set of fixed points, show that the system splits into uncountably many independent linear systems, and give the limit of each trajectory explicitly. As a corollary, we obtain the continuous-time analogue of the three-locus system of \cite{b3} (Corollary~\ref{cor:4.1}).

At the end of each section we compare the discrete and continuous models. The two models always have the same fixed points. For the multi-locus systems they also have the same invariant sets and the same limit points, but the convergence is geometric in discrete time and exponential in continuous time. The main differences are the following: (i) for the rational operator, the sets of initial points attracted to a given fixed point may be different (see the end of Section~\ref{sec:1}); (ii) for the two-locus system and the six-parameter QSO, the simplex is invariant under weaker conditions on the parameters ($a_{ij}\ge 0$ instead of $a_{ij}\in[0,1]$); (iii) some processes which finish in finitely many steps in discrete time (for example, $W(1,y)=(1,1)$ for the rational operator) happen only asymptotically in continuous time.

\section{Continuous-time dynamics of a dioecious population with different fitness of genotypes}\label{sec:1}

In this section we consider the six-parameter evolution operator $W\colon[0,1]^2\to[0,1]^2$ of a dioecious population, which was introduced in \cite{b1}:
\begin{equation}\label{eq:1.1}
  \begin{aligned}
  x'&=\frac{axy+b(x(1-y)+y(1-x))}{axy+b(x(1-y)+y(1-x))+c(1-x)(1-y)}, \\
  y'&=\frac{\alpha xy+\beta(x(1-y)+y(1-x))}{\alpha xy+\beta(x(1-y)+y(1-x))+\gamma(1-x)(1-y)},
  \end{aligned}
\end{equation}
where
\[
  \begin{gathered}
  x=x_1,\quad 1-x=x_2,\quad y=y_1,\quad 1-y=y_2, \\
  a,b,c,\alpha,\beta,\gamma\ge 0,\quad a+b\ne 0,\quad\alpha+\beta\ne 0.
  \end{gathered}
\]
It is easy to see that both denominators in~\eqref{eq:1.1} are positive on the whole square $S=\{(x,y):0\le x\le 1,\ 0\le y\le 1\}$ if and only if
\begin{equation}\label{eq:1.2}
  a,b,c,\alpha,\beta,\gamma>0.
\end{equation}

\paragraph{Continuous-time system.} Replacing the change over one generation by the rate of change, we get the following system:
\begin{equation}\label{eq:1.3}
  \begin{aligned}
  \frac{dx}{dt}&=\frac{axy+b(x(1-y)+y(1-x))}{axy+b(x(1-y)+y(1-x))+c(1-x)(1-y)}-x, \\
  \frac{dy}{dt}&=\frac{\alpha xy+\beta(x(1-y)+y(1-x))}{\alpha xy+\beta(x(1-y)+y(1-x))+\gamma(1-x)(1-y)}-y.
  \end{aligned}
\end{equation}
We write this system briefly as $\frac{dz}{dt}=W(z)-z$, where $z=(x,y)$. For an initial point $z^0=(x^0,y^0)\in S$, the solution $z(t)=(x(t),y(t))$, $t\ge 0$, of~\eqref{eq:1.3} with $z(0)=z^0$ is called the \emph{trajectory} of $z^0$. The main problem is to find $\lim\limits_{t\to\infty}z(t)$ for every $z^0\in S$.

\begin{lemma}\label{lem:1.1}
Let $a,b,c,\alpha,\beta,\gamma\ge 0$, $a+b>0$ and $\alpha+\beta>0$. Then:
\begin{enumerate}[label=\alph*)]
\item the denominators of both fractions in~\eqref{eq:1.1} are positive at the interior points of $S$; if condition~\eqref{eq:1.2} holds, then they are positive on the whole $S$;

\item if condition~\eqref{eq:1.2} holds, then for each $z^0=(x^0,y^0)\in S$ the solution of~\eqref{eq:1.3} with $z(0)=z^0$ exists for all $t\ge 0$, is unique, lies in $S$, and
\begin{equation}\label{eq:1.4}
  x^0e^{-t}\le x(t)\le 1-(1-x^0)e^{-t},\qquad y^0e^{-t}\le y(t)\le 1-(1-y^0)e^{-t}.
\end{equation}
\end{enumerate}
\end{lemma}

\begin{proof}
a) The numbers $xy$, $x(1-y)+y(1-x)$ and $(1-x)(1-y)$ are nonnegative on $S$, their sum is $1$, and in the interior of $S$ all of them are positive. Since $a,b\ge 0$ and $a+b>0$, the denominator
\[
  axy+b(x(1-y)+y(1-x))+c(1-x)(1-y)
\]
is positive in the interior of $S$. If, in addition, $a,b,c>0$, then on the whole $S$ it is not less than $\min\{a,b,c\}>0$. The second denominator is considered in the same way.

b) Under condition~\eqref{eq:1.2} the right-hand side of~\eqref{eq:1.3} is continuously differentiable in a neighborhood of $S$, so a local solution exists and is unique. On the side $x=0$ the first component of the vector field is nonnegative, and on the side $x=1$ it is nonpositive; the same is true for the second component on the sides $y=0$ and $y=1$. Hence $S$ is positively invariant. Since $S$ is compact, every solution starting in $S$ is defined for all $t\ge 0$. Finally, by~\eqref{eq:1.1} we have $0\le x'\le 1$; therefore $\frac{dx}{dt}\ge -x$ and $\frac{d}{dt}(1-x)\ge -(1-x)$. Thus the functions $e^tx(t)$ and $e^t(1-x(t))$ do not decrease, and this gives the estimates for $x(t)$ in~\eqref{eq:1.4}. The estimates for $y(t)$ are obtained in the same way.
\end{proof}

\paragraph{Fixed points.} The fixed points of~\eqref{eq:1.3} are the points where the right-hand side vanishes, i.e., the solutions of $W(z)=z$. Thus they are the same as the fixed points of the operator studied in \cite{b1} (see system (2.1) there). Reducing to a common denominator, we can rewrite~\eqref{eq:1.3} as
\begin{equation}\label{eq:1.5}
  \begin{aligned}
  \frac{dx}{dt}&=\frac{(1-x)[(a-2b+c)xy+by+(b-c)x]}{axy+b(x(1-y)+y(1-x))+c(1-x)(1-y)}, \\
  \frac{dy}{dt}&=\frac{(1-y)[(\alpha-2\beta+\gamma)xy+\beta x+(\beta-\gamma)y]}{\alpha xy+\beta(x(1-y)+y(1-x))+\gamma(1-x)(1-y)}.
  \end{aligned}
\end{equation}

Under condition~\eqref{eq:1.2} only two fixed points lie on the boundary of $S$: $z_0=(0,0)$ and $z_3=(1,1)$. Indeed, on the side $x=1$ the second equation becomes $\frac{dy}{dt}=1-y$, on the side $x=0$ the first component vanishes only for $y=0$, and the sides $y=1$ and $y=0$ are considered in the same way. If $b/c+\beta/\gamma<1$, then there is a unique interior fixed point
\begin{equation}\label{eq:1.6}
  z_2=\left(\frac{(c-b)\gamma-c\beta}{(c-b)(\alpha+\gamma)+(a-c)\beta},\ \frac{(\gamma-\beta)c-\gamma b}{(\gamma-\beta)(a+c)+(\alpha-\gamma)b}\right),
\end{equation}
and if $b/c+\beta/\gamma\ge 1$, then there is no interior fixed point (see Lemma~\ref{lem:1.3}). Note that the points $(b/(b-a),1)$ and $(1,\beta/(\beta-\alpha))$, which formally satisfy $W(z)=z$ in \cite{b1}, do not belong to $S$ under condition~\eqref{eq:1.2} (or they are not defined).

\paragraph{Symmetric case.} To simplify the problem, as in \cite{b1}, we consider the case $a=\alpha$, $b=\beta$, $c=\gamma$, where all parameters are positive. Then both fractions in~\eqref{eq:1.1} are equal to the function
\[
  F(x,y)=\frac{axy+b(x(1-y)+y(1-x))}{axy+b(x(1-y)+y(1-x))+c(1-x)(1-y)}
\]
from \cite{b1}, and~\eqref{eq:1.3} becomes $\frac{dx}{dt}=F(x,y)-x$, $\frac{dy}{dt}=F(x,y)-y$. Subtracting the second equation from the first one, we get $\frac{d}{dt}(x-y)=-(x-y)$; hence the diagonal $M=\{(x,y)\in S:x=y\}$ is invariant. Adding the equations, we get
\begin{equation}\label{eq:1.7}
  \begin{aligned}
  \frac{d}{dt}(x+y)&=2F(x,y)-(x+y) \\
  &=\frac{a\,xy((1-x)+(1-y))+b(x-y)^2+(2b-c)(x+y)(1-x)(1-y)}{axy+b(x(1-y)+y(1-x))+c(1-x)(1-y)}.
  \end{aligned}
\end{equation}
On $M$, equality~\eqref{eq:1.7} reduces to $\frac{dx}{dt}=f(x)-x$, where
\[
  f(x)=\frac{ax^2+2bx(1-x)}{ax^2+2bx(1-x)+c(1-x)^2}
\]
is the function from \cite{b1}, and
\[
  f(x)-x=\frac{x(1-x)(ax+(2b-c)(1-x))}{ax^2+2bx(1-x)+c(1-x)^2}.
\]
Hence $f(x)-x$ vanishes at $0$, at $1$ and, if $c>2b$, at the interior point $x^{*}=(c-2b)/(a-2b+c)$; if $c\le 2b$, then there is no interior zero.

\begin{theorem}\label{thm:1.1}
Let $a=\alpha>0$, $b=\beta>0$, $c=\gamma>0$, and let $z^0=(x^0,y^0)\in S$. Then:
\begin{enumerate}[label=(\roman*)]
\item $x(t)-y(t)=(x^0-y^0)e^{-t}$ for all $t\ge 0$; in particular, every trajectory tends to $M$;

\item if $c\le 2b$, then
\[
  \lim\limits_{t\to\infty} z(t)=\begin{cases}
  (0,0), & F(x^0,y^0)=0, \\
  (1,1), & F(x^0,y^0)>0;
  \end{cases}
\]

\item if $c>2b$ and $a=c$, then the stable set $\tilde{\eta}$ of $(x^{*},x^{*})$ is $\{(x,y)\in S:x+y=2x^{*}\}$, and
\[
  \lim\limits_{t\to\infty} z(t)=\begin{cases}
  (0,0), & F(x^0,y^0)<x^{*}, \\
  (x^{*},x^{*}), & F(x^0,y^0)=x^{*}, \\
  (1,1), & F(x^0,y^0)>x^{*}.
  \end{cases}
\]
\end{enumerate}
\end{theorem}

\begin{proof}
Part (i) follows from the equality $\frac{d}{dt}(x-y)=-(x-y)$. Let $c\le 2b$. Then every term in the numerator of~\eqref{eq:1.7} is nonnegative, and on $S$ the numerator vanishes only at $(0,0)$ and $(1,1)$; by Lemma~\ref{lem:1.1}(a), the denominator is positive on $S$. Hence $x+y$ strictly increases along every nonconstant trajectory and has a limit. By (i), $x(t)$ and $y(t)$ have the same limit, which must be a fixed point on $M$, i.e., $(0,0)$ or $(1,1)$. If $z^0\ne(0,0)$, then $x^0+y^0>0$, and the limit is $(1,1)$. Since $a,b>0$, on $S$ the equality $F(x,y)=0$ holds only at $(0,0)$. This proves (ii).

Now we prove (iii). Let $a=c$. Then $2x^{*}=(c-2b)/(c-b)\in(0,1)$, and from~\eqref{eq:1.7} by a direct computation we get
\begin{gather*}
  \frac{d}{dt}(x+y)=\frac{(c-b)(x+y-2x^{*})(x(1-y)+y(1-x))}{cxy+b(x(1-y)+y(1-x))+c(1-x)(1-y)}, \\
  2(F(x,y)-x^{*})=(x+y-2x^{*})\bigl(1+\rho(x,y)\bigr),\\
  \rho(x,y)=\frac{(c-b)(x(1-y)+y(1-x))}{cxy+b(x(1-y)+y(1-x))+c(1-x)(1-y)}.
\end{gather*}
Since $c>b$ and $x(1-y)+y(1-x)\ge 0$, where the equality holds only at $(0,0)$ and $(1,1)$, the line $\{(x,y)\in S:x+y=2x^{*}\}$ is invariant, and by (i) every trajectory on this line converges to $(x^{*},x^{*})$. If $x^0+y^0<2x^{*}$, then $x+y$ decreases and has a limit, which must be the fixed point $(0,0)$; if $x^0+y^0>2x^{*}$, then in the same way we get convergence to $(1,1)$. By the second equality, $F(x,y)-x^{*}$ and $x+y-2x^{*}$ have the same sign, so these three cases are exactly the cases in (iii).
\end{proof}

\paragraph{General case.} It is known \cite{b1} that $W(1,y)=W(x,1)=(1,1)$. By~\eqref{eq:1.5}, $\frac{dx}{dt}=0$ on the side $x=1$. Therefore, under condition~\eqref{eq:1.2}, this side is invariant for~\eqref{eq:1.3}, and for $x^0=1$ we have
\begin{equation}\label{eq:1.8}
  x(t)\equiv 1,\qquad y(t)=1-(1-y^0)e^{-t}\to 1.
\end{equation}
The side $y=1$ has the same property. Thus the trajectories starting on these sides tend to $(1,1)$. But, unlike the discrete case, they do not reach $(1,1)$ in finite time, except the case when they start at $(1,1)$.

For $x,y<1$, as in \cite{b1}, we use the following notation:
\[
  u=\frac{x}{1-x},\quad v=\frac{y}{1-y},\quad A=\frac{a}{c},\quad B=\frac{b}{c},\quad C=\frac{\alpha}{\gamma},\quad D=\frac{\beta}{\gamma}.
\]
(In \cite{b1} these variables were denoted by $s,t$; here $t$ denotes time, so we write $u,v$.) In these variables the operator $W$ has the form $T\colon u'=Auv+B(u+v)$, $v'=Cuv+D(u+v)$ \cite{b1}. Dividing the numerator and the denominator in~\eqref{eq:1.5} by $c(1-x)(1-y)$, we get $\frac{dx}{dt}=(1-x)(u'-u)/(1+u')$. Since $\frac{du}{dt}=(1+u)^2\frac{dx}{dt}$ and $1-x=1/(1+u)$, system~\eqref{eq:1.3} takes the form
\begin{equation}\label{eq:1.9}
  \begin{aligned}
  \frac{du}{dt}&=\frac{(1+u)(u'-u)}{1+u'},\qquad\frac{dv}{dt}=\frac{(1+v)(v'-v)}{1+v'}, \\
  u'&=Auv+B(u+v),\qquad v'=Cuv+D(u+v).
  \end{aligned}
\end{equation}

Under condition~\eqref{eq:1.2} we have $A,B,C,D>0$. The right-hand side of~\eqref{eq:1.9} is defined on $[0,+\infty)^2$ (since $1+u'\ge 1$ and $1+v'\ge 1$), points inward on the coordinate axes, and satisfies $\frac{du}{dt}\le 1+u$, $\frac{dv}{dt}\le 1+v$. Hence every solution of~\eqref{eq:1.9} is defined for all $t\ge 0$ and stays in $[0,+\infty)^2$. If $x^0,y^0<1$, then by~\eqref{eq:1.4} we have $x(t),y(t)<1$ for all $t\ge 0$, and the trajectories of~\eqref{eq:1.3} and~\eqref{eq:1.9} correspond to each other by $u=x/(1-x)$, $v=y/(1-y)$. Note that $u'-u$ and $v'-v$ are the changes over one step of the discrete system; in~\eqref{eq:1.9} they are multiplied by the positive factors $(1+u)/(1+u')$ and $(1+v)/(1+v')$.

\begin{lemma}\label{lem:1.2}
Let $x^0,y^0<1$. A trajectory of~\eqref{eq:1.3} converges in $S$ if and only if the corresponding trajectory of~\eqref{eq:1.9} converges coordinatewise in the extended quadrant $[0,+\infty]^2$. Moreover, $x(t)\to 1$ ($y(t)\to 1$) if and only if $u(t)\to+\infty$ ($v(t)\to+\infty$).
\end{lemma}

\begin{proof}
It follows from the relation $u=x/(1-x)$ and its inverse $x=u/(1+u)$, which are continuous if we set $x=1\leftrightarrow u=+\infty$. The same is true for $y$ and $v$.
\end{proof}

Since the factors are positive, system~\eqref{eq:1.9} and the operator $T$ have the same fixed points. As in \cite{b1}, if the denominators below are not zero, we denote
\[
  O=(0,0),\qquad P=\left(\frac{B+D-1}{(B-1)C-AD},\ \frac{B+D-1}{(D-1)A-BC}\right)
\]
and
\[
  \mathcal{P}=\left\{(A,B,C,D)\in\mathbb{R}_{+}^4:\ \frac{B+D-1}{(B-1)C-AD}>0,\ \frac{B+D-1}{(D-1)A-BC}>0\right\}.
\]

\begin{lemma}\label{lem:1.3}
Let $A,B,C,D>0$. If $B+D<1$, then the fixed points of~\eqref{eq:1.9} in $[0,+\infty)^2$ are $O$ and $P$, and $P\in(0,+\infty)^2$; if $B+D\ge 1$, then $O$ is the only fixed point. In particular, $(A,B,C,D)\in\mathcal{P}$ if and only if $B+D<1$.
\end{lemma}

\begin{proof}
Since $B,D>0$, every nonzero fixed point satisfies $u,v>0$. Adding its two equations, we get $(1-B-D)(u+v)=(A+C)uv$, which is impossible for $B+D\ge 1$, because $A+C>0$. If $B+D<1$, then dividing the equations by $uv$, we get a linear system for $1/u$ and $1/v$; its unique solution gives the point $P$. Since $B,D<1$ and $A,C>0$, both numerators $B+D-1$ and both denominators in $P$ are negative, so $P\in(0,+\infty)^2$. Conversely, if $P$ is positive, then the same equality gives $B+D<1$.
\end{proof}

To find the types of the fixed points, we linearize~\eqref{eq:1.9}. At a fixed point we have $u'=u$ and $v'=v$, so the derivatives of the factors are multiplied by zero, and the factors are equal to $1$. Hence, at a fixed point, the Jacobian matrix of~\eqref{eq:1.9} is
\begin{equation}\label{eq:1.10}
  J(u,v)-I=\begin{pmatrix}
  Av+B-1 & Au+B \\
  Cv+D & Cu+D-1
  \end{pmatrix},
\end{equation}
where $J(u,v)$ is the Jacobian matrix of $T$ (see formula (2.9) in \cite{b1}) and $I$ is the identity matrix. Thus its eigenvalues are $\lambda-1$, where $\lambda$ is an eigenvalue of $J$.

At $O$ the matrix $J(O)-I$ has the eigenvalues $-1$ (with eigenvector $(1,-1)$) and $B+D-1$. Therefore, $O$ is a hyperbolic attractor if $B+D<1$, nonhyperbolic if $B+D=1$, and a saddle if $B+D>1$; this agrees with the discrete case \cite{b1}. Let $P=(u,v)$, $uv\ne 0$. Dividing the equality $u=Auv+B(u+v)$ by $u$ and by $v$, we get $Av+B-1=-Bv/u$ and $Au+B=(1-B)u/v$; in the same way, from $v=Cuv+D(u+v)$ we get $Cv+D=(1-D)v/u$ and $Cu+D-1=-Du/v$. Hence
\begin{equation}\label{eq:1.11}
  J(P)-I=\begin{pmatrix}
  -Bv/u & (1-B)u/v \\
  (1-D)v/u & -Du/v
  \end{pmatrix},\qquad\det(J(P)-I)=B+D-1.
\end{equation}

\begin{theorem}\label{thm:1.2}
Let condition~\eqref{eq:1.2} hold.
\begin{enumerate}[label=\arabic*.]
\item The point $z_0$ is an attractor for $B+D<1$, nonhyperbolic for $B+D=1$, and a saddle for $B+D>1$. In the attractor case, $z_0$ has a neighborhood $U\subset S$ such that $z(t)\to z_0$ for all $z^0\in U$. In the saddle case, no trajectory starting in $S\setminus\{z_0\}$ tends to $z_0$.

\item If $B+D<1$, then $z_2$ is a saddle: there is an invariant curve $\tilde{\eta}$ through $z_2$ such that $z(t)\to z_2$ for every $z^0\in\tilde{\eta}$.

\item The point $z_3$ is an attractor: it has a neighborhood $U\subset S$ such that $z(t)\to z_3$ for all $z^0\in U$.
\end{enumerate}
\end{theorem}

\begin{proof}
At $z_0$ the Jacobian matrix in the variables $u,v$ has the eigenvalues $-1$ and $B+D-1$. So in the hyperbolic cases the type of $z_0$ and the local attraction follow from the linearization; for $B+D=1$ one of the eigenvalues is zero. Let $B+D>1$ and $q=u+v$. Then, uniformly on the nonnegative quadrant,
\[
  \frac{dq}{dt}=(B+D-1)q+O(q^2),\qquad(u,v)\to O.
\]
Hence $\frac{dq}{dt}\ge\frac{1}{2}(B+D-1)q>0$ near $O$ for $q>0$, and no trajectory with $z^0\ne z_0$ and $x^0,y^0<1$ converges to $z_0$. The trajectories starting on the sides $x=1$ or $y=1$ tend to $z_3$ by~\eqref{eq:1.8}.

Let $B+D<1$. By Lemma~\ref{lem:1.3}, there is a unique interior fixed point $z_2$. The determinant of the matrix~\eqref{eq:1.11} is negative, so this matrix has two real eigenvalues with different signs. By the stable manifold theorem, there is a one-dimensional stable manifold through $z_2$; its part in $S$ is the curve $\tilde{\eta}$.

Finally, we write the coordinates of $W$ as
\[
  W_1=1-\frac{c(1-x)(1-y)}{Q_1(x,y)},\qquad W_2=1-\frac{\gamma(1-x)(1-y)}{Q_2(x,y)},
\]
where $Q_1,Q_2$ are the corresponding denominators. Since $Q_1(z_3)=a>0$ and $Q_2(z_3)=\alpha>0$, we get $DW(z_3)=0$. Therefore, $D(W-\operatorname{id})(z_3)=-I$, and $z_3$ is locally asymptotically stable.
\end{proof}

\subsection*{Comparison of the results for the discrete-time and continuous-time systems}

\begin{enumerate}[label=\arabic*.]
\item Under condition~\eqref{eq:1.2} both systems have the fixed points $z_0$, $z_3$ on the boundary and, if and only if $B+D<1$, the interior saddle point $z_2$. In the hyperbolic cases the local types of these points are the same; for $B+D=1$ the point $z_0$ is nonhyperbolic in both systems. Note that from $D(W-\operatorname{id})=DW-I$, i.e., from the shift $\mu=\lambda-1$ of the eigenvalues, it does not follow directly that the types are the same; for example, at $z_2$ the second eigenvalue of the discrete system has modulus less than one. The point $z_3$ is attracting in both systems, and in the discrete system it is superattracting.

\item The rates of convergence are different. Some processes finish in one step in the discrete system ($W(1,y)=(1,1)$, and $W(z^0)\in M$ in the symmetric case), but in the continuous system they happen only asymptotically, with the rate $e^{-t}$. On the other hand, near $z_3$ the discrete system converges faster.

\item The stable sets may be different. Let $a=\alpha=2$, $b=\beta=1/5$, $c=\gamma=1$; then $x^{*}=3/13$. One step of the discrete system maps every point to the diagonal; therefore, the stable set of $(x^*,x^*)$ for the discrete system is the curve $F(x,y)=3/13$, i.e., $H(x,y)=5(x+y)+13xy-3=0$. This curve is not invariant for the continuous system: at its point $(3/5,0)$ we have $\frac{dx}{dt}=-24/65$ and $\frac{dy}{dt}=3/13$, hence $\frac{dH}{dt}=72/65>0$. Thus it is not the stable set of the saddle point for the continuous system.
\end{enumerate}

\section{Continuous-time dynamics of a two-locus system}\label{sec:2}

In this section we study the continuous-time system corresponding to the evolution operator of the frequencies of gametes in a two-locus system. This is a two-parameter quadratic operator on the 3-dimensional simplex; its discrete-time dynamics was studied in \cite{b2}. We find the set of fixed points (it is a continuum set), give the limit of each trajectory, and compare the results with the discrete-time case. Note that this operator is the particular case $x_5=x_6=x_7=0$ of the six-parameter QSO studied in Section~\ref{sec:4}. But we consider it separately, because here all formulas can be written explicitly, and the comparison with the discrete model is easy to see.

The operator studied in \cite{b2} is
\begin{equation}\label{eq:2.1}
  W\colon\ \left\{\begin{aligned}
  x'&=x+a\cdot(yu-xv), \\
  y'&=y-a\cdot(yu-xv), \\
  u'&=u-b\cdot(yu-xv), \\
  v'&=v+b\cdot(yu-xv),
  \end{aligned}\right.
\end{equation}
where $a,b\in[0,1]$; it maps the simplex
\[
  S^3=\{(x,y,u,v)\in\mathbb{R}^4:x,y,u,v\ge 0,\ x+y+u+v=1\}
\]
to itself.

\paragraph{Continuous-time system.} The corresponding continuous-time system is
\begin{equation}\label{eq:2.2}
  \left\{\begin{aligned}
  \frac{dx}{dt}&=a\cdot(yu-xv), \\
  \frac{dy}{dt}&=-a\cdot(yu-xv), \\
  \frac{du}{dt}&=-b\cdot(yu-xv), \\
  \frac{dv}{dt}&=b\cdot(yu-xv),
  \end{aligned}\right.
\end{equation}
where $a,b\in[0,1]$. Its right-hand sides are the differences $x'-x$, $y'-y$, $u'-u$, $v'-v$ of~\eqref{eq:2.1}. (In \cite{b2} the points of $S^3$ are denoted by $t$; here $t$ denotes time, so we write the points in coordinates.)

Since the right-hand sides of~\eqref{eq:2.2} are polynomials, for every initial point in $S^3$ there is a unique local solution \cite{b10}. Adding the equations of~\eqref{eq:2.2}, we get $\frac{d}{dt}(x+y+u+v)=0$. Moreover, on the boundary of $S^3$ the vector field points into $S^3$: if $x=0$, then $\frac{dx}{dt}=ayu\ge 0$; if $y=0$, then $\frac{dy}{dt}=axv\ge 0$; if $u=0$, then $\frac{du}{dt}=bxv\ge 0$; if $v=0$, then $\frac{dv}{dt}=byu\ge 0$. Hence $S^3$ is positively invariant, and since it is compact, every solution starting in $S^3$ is defined for all $t\ge 0$. We call it the trajectory of the initial point. The main problem is to study its behavior as $t\to\infty$.

Using $x+y+u+v=1$, one can rewrite~\eqref{eq:2.2} as
\begin{equation}\label{eq:2.3}
  \left\{\begin{aligned}
  \frac{dx}{dt}&=x^2+xy+xu+(1-a)xv+ayu-x, \\
  \frac{dy}{dt}&=xy+y^2+(1-a)yu+axv+yv-y, \\
  \frac{du}{dt}&=xu+(1-b)yu+u^2+bxv+uv-u, \\
  \frac{dv}{dt}&=(1-b)xv+yv+byu+uv+v^2-v.
  \end{aligned}\right.
\end{equation}
Note that the quadratic parts of the right-hand sides of~\eqref{eq:2.3} are the coordinates of the QSO (1.2) of \cite{b2}. Thus~\eqref{eq:2.2} has the form
\[
  \frac{dx_k}{dt}=\sum_{i,j=1}^m P_{ij,k}x_ix_j-x_k,
\]
i.e., it is the continuous-time analogue of this QSO.

\paragraph{Limit points.} The case $a=b=0$ is trivial (every point is fixed), so we do not consider it. For $a,b\in[0,1]$ with $a+b\ne 0$ the right-hand sides of~\eqref{eq:2.2} vanish if and only if $yu-xv=0$. Hence~\eqref{eq:2.2} and~\eqref{eq:2.1} have the same set of fixed points:
\[
  \operatorname{Fix}(W)=\{(x,y,u,v)\in S^3:\ yu-xv=0\}.
\]
This is a continuum set of fixed points. The limit of every trajectory is given in the following theorem.

\begin{theorem}\label{thm:2.1}
Let $a,b\in[0,1]$, $a+b\ne 0$, and let $(x_0,y_0,u_0,v_0)\in S^3$.
\begin{enumerate}[label=\arabic*.]
\item If $(x_0+y_0)(u_0+v_0)=0$, then $(x_0,y_0,u_0,v_0)$ is a fixed point.

\item If $(x_0+y_0)(u_0+v_0)\ne 0$, then the trajectory of~\eqref{eq:2.2} has the following limit:
\[
  \begin{aligned}
  &\lim\limits_{t\to\infty}(x(t),y(t),u(t),v(t))=(G(x_0,u_0)(x_0+y_0),\ G(y_0,v_0)(x_0+y_0), \\
  &\quad G(x_0,u_0)(u_0+v_0),\ G(y_0,v_0)(u_0+v_0))\in\operatorname{Fix}(W),
  \end{aligned}
\]
where
\[
  G(x,u)=\frac{bx+au}{(u_0+v_0)a+(x_0+y_0)b}.
\]
\end{enumerate}
\end{theorem}

\begin{proof}
For each $\alpha\in[0,1]$ the set
\[
  X_{\alpha}=\{(x,y,u,v)\in S^3:\ x+y=\alpha,\ u+v=1-\alpha\}
\]
is invariant for~\eqref{eq:2.2}. Indeed,
\begin{gather*}
  \frac{d}{dt}(x+y)=a\cdot(yu-xv)-a\cdot(yu-xv)=0,\\
  \frac{d}{dt}(u+v)=-b\cdot(yu-xv)+b\cdot(yu-xv)=0.
\end{gather*}
Note also that
\[
  S^3=\bigcup_{\alpha\in[0,1]} X_{\alpha}.
\]
Part~1 of the theorem corresponds to the cases $\alpha=0$ and $\alpha=1$. Indeed, on the sets
\[
  X_0=\{(0,0,u,v)\in S^3:\ u+v=1\},\qquad X_1=\{(x,y,0,0)\in S^3:\ x+y=1\}
\]
we have $yu-xv=0$, so all their points are fixed.

Now to prove Part~2, we fix $\alpha\in(0,1)$. Since $X_{\alpha}$ is invariant, it suffices to study~\eqref{eq:2.2} on $X_{\alpha}$. To do this, we replace $y=\alpha-x$ and $v=1-\alpha-u$. Then $yu-xv=\alpha u-(1-\alpha)x$, and~\eqref{eq:2.2} reduces to the linear system
\begin{equation}\label{eq:2.4}
  \left\{\begin{aligned}
  \frac{dx}{dt}&=-(1-\alpha)ax+a\alpha u, \\
  \frac{du}{dt}&=(1-\alpha)bx-b\alpha u,
  \end{aligned}\right.
\end{equation}
where $x\in[0,\alpha]$, $u\in[0,1-\alpha]$. Its fixed points are the same as for the operator $W_{\alpha}$ from \cite{b2}:
\[
  \operatorname{Fix}(W_{\alpha})=\{(x,u)\in[0,\alpha]\times[0,1-\alpha]:\ (1-\alpha)x-\alpha u=0\},
\]
and its matrix is $M_{\alpha}-I_2$, where $M_{\alpha}$ is the matrix (2.2) of \cite{b2} and $I_2$ is the $2\times 2$ identity matrix:
\begin{equation}\label{eq:2.5}
  M_{\alpha}-I_2=\begin{pmatrix}
  -a+a\alpha & a\alpha \\
  (1-\alpha)b & -b\alpha
  \end{pmatrix},\qquad M_{\alpha}=\begin{pmatrix}
  1-a+a\alpha & a\alpha \\
  (1-\alpha)b & 1-b\alpha
  \end{pmatrix}.
\end{equation}
By \cite{b2}, the eigenvalues of $M_{\alpha}$ are
\begin{equation}\label{eq:2.6}
  \lambda_1=1,\qquad\lambda_2=1-(1-\alpha)a-\alpha b.
\end{equation}
Hence the eigenvalues of $M_{\alpha}-I_2$ are $0$ and $\lambda_2-1=-(1-\alpha)a-\alpha b$. Since $a+b\ne 0$ and $\alpha\in(0,1)$, we have $0<(1-\alpha)a+\alpha b\le 1$; therefore $0\le\lambda_2<1$ and $\lambda_2-1<0$.

The solution of~\eqref{eq:2.4} with the initial point $(x_0,u_0)$ is
\begin{equation}\label{eq:2.7}
  (x(t),u(t))^T=e^{t(M_{\alpha}-I_2)}(x_0,u_0)^T,\qquad t\ge 0.
\end{equation}
Therefore, we need to find the matrix $e^{t(M_{\alpha}-I_2)}$. By the Cayley--Hamilton theorem we get
\begin{equation}\label{eq:2.8}
  e^{t(M_{\alpha}-I_2)}=\frac{\lambda_2e^{(\lambda_1-1)t}-\lambda_1e^{(\lambda_2-1)t}}{\lambda_2-\lambda_1}\cdot I_2+\frac{e^{(\lambda_2-1)t}-e^{(\lambda_1-1)t}}{\lambda_2-\lambda_1}\cdot M_{\alpha}.
\end{equation}
Since $\lambda_2-1<0$, we obtain the following limit:
\begin{equation}\label{eq:2.9}
  \begin{aligned}
  \lim\limits_{t\to\infty} e^{t(M_{\alpha}-I_2)}&=\frac{\lambda_2}{\lambda_2-\lambda_1}\cdot I_2-\frac{1}{\lambda_2-\lambda_1}\cdot M_{\alpha} \\
  &=\frac{1}{(1-\alpha)a+\alpha b}\cdot\begin{pmatrix}
  \alpha b & \alpha a \\
  (1-\alpha)b & (1-\alpha)a
  \end{pmatrix}.
  \end{aligned}
\end{equation}
Using this limit, for any $(x_0,u_0)\in[0,\alpha]\times[0,1-\alpha]$ we get
\begin{equation}\label{eq:2.10}
  \lim\limits_{t\to\infty}\begin{pmatrix} x(t)\\ u(t)\end{pmatrix}=\frac{bx_0+au_0}{(1-\alpha)a+\alpha b}\cdot\begin{pmatrix}\alpha\\ 1-\alpha\end{pmatrix}\in\operatorname{Fix}(W_{\alpha}).
\end{equation}
Since $\alpha=x_0+y_0$, $1-\alpha=u_0+v_0$, $y=\alpha-x$, $v=1-\alpha-u$ and $G(x_0,u_0)+G(y_0,v_0)=1$, Part~2 follows from~\eqref{eq:2.10}. The theorem is proved.
\end{proof}

\paragraph{Biological interpretation.} The results of Theorem~\ref{thm:2.1} have the following biological interpretation. Let $(x_0,y_0,u_0,v_0)\in S^3$ be an initial state, i.e., the distribution of the gametes $A_1B_1$, $A_1B_2$, $A_2B_1$, $A_2B_2$. Theorem~\ref{thm:2.1} says that the population tends to an equilibrium state with the passage of time. Part~1 means that if at the initial time all gametes carry the allele $A_1$ (then $u_0=v_0=0$) or all of them carry the allele $A_2$ (then $x_0=y_0=0$), then the state does not change. Note that the presence of only two gametes is not enough for this: for example, for $a+b>0$ the point $(1/2,0,0,1/2)$ is not a fixed point. Part~2 means that the limit frequencies of the gametes
\[
  G(x_0,u_0)(x_0+y_0),\quad G(y_0,v_0)(x_0+y_0),\quad G(x_0,u_0)(u_0+v_0),\quad G(y_0,v_0)(u_0+v_0)
\]
depend on the initial state. From the existence of the limit of any trajectory and from the form of $\operatorname{Fix}(W)$ it follows that
\[
  \lim\limits_{t\to\infty}(y(t)u(t)-x(t)v(t))=0.
\]
Biologically, this means that the population asymptotically goes to a state of linkage equilibrium with respect to the two loci.

\subsection*{Comparison of the results for the discrete-time and continuous-time systems}

\begin{enumerate}[label=\arabic*.]
\item The limit points are the same. For $a,b\in[0,1]$, $a+b\ne 0$, both systems have the same set of fixed points $\operatorname{Fix}(W)=\{yu-xv=0\}$, the same invariant sets $X_{\alpha}$, and each trajectory has the same limit.

\item The convergence is different: in the discrete and continuous cases we have, respectively,
\[
  y_nu_n-x_nv_n=(y_0u_0-x_0v_0)\lambda_2^n,\qquad y(t)u(t)-x(t)v(t)=(y_0u_0-x_0v_0)e^{(\lambda_2-1)t}.
\]
For $0<\alpha<1$ a nonzero initial linkage disequilibrium keeps its sign for all $t\ge 0$ in the continuous case. In the discrete case it keeps its sign if $\lambda_2>0$ and becomes zero after one step if $\lambda_2=0$ (i.e., $a=b=1$). For $\alpha=0,1$ it is identically zero.

\item The conditions on the parameters are different. In the discrete case the condition $a,b\in[0,1]$ is necessary for $W$ to map $S^3$ to itself: if $a>1$, then $y'<0$ at the point $(0,\varepsilon,1-\varepsilon,0)$ for $0<\varepsilon<1-1/a$, and if $b>1$, then $u'<0$ at the point $(0,1-\varepsilon,\varepsilon,0)$ for $0<\varepsilon<1-1/b$. In the continuous case, as shown above, $S^3$ is invariant for~\eqref{eq:2.2} for all $a,b\ge 0$.
\end{enumerate}

\section{Trajectories of the continuous-time system associated with a quadratic stochastic operator on the 6-dimensional simplex}\label{sec:4}

In this section we study the continuous-time system corresponding to a six-parameter QSO. This operator contains the operators of the two-locus and three-locus systems as particular cases. We find its fixed points, show that the system splits into uncountably many linear systems, and give the limit of every trajectory.

In \cite{b4}, by the methods of \cite{b8}, the following six-parameter QSO on the 6-dimensional simplex $S^6$ was studied:
\begin{equation}\label{eq:4.1}
  W\colon\quad \begin{aligned}
  x'_1&=x_1+a_{12}(x_2x_3-x_1x_4)+a_{13}(x_2x_5-x_1x_6), \\
  x'_2&=x_2-a_{12}(x_2x_3-x_1x_4)-a_{13}(x_2x_5-x_1x_6), \\
  x'_3&=x_3+a_{21}(x_4x_1-x_3x_2)+a_{23}(x_4x_5-x_3x_6), \\
  x'_4&=x_4-a_{21}(x_4x_1-x_3x_2)-a_{23}(x_4x_5-x_3x_6), \\
  x'_5&=x_5+a_{31}(x_6x_1-x_5x_2)+a_{32}(x_6x_3-x_5x_4), \\
  x'_6&=x_6-a_{31}(x_6x_1-x_5x_2)-a_{32}(x_6x_3-x_5x_4), \\
  x'_7&=x_7,
  \end{aligned}
\end{equation}
where $x_1+x_2+x_3+x_4+x_5+x_6=1-x_7$ and $a_{ij}\in[0,1]$, $i,j=1,2,3$, $i\ne j$, are parameters. In \cite{b4} the limit of the trajectory $\{x^{(n)}=W(x^{(n-1)})\}_{n=1}^{\infty}$ was found for every $x^{(0)}\in S^6$. (In \cite{b4} the points of $S^6$ are denoted by $t$; here we denote them by $x$.)

The corresponding continuous-time system \cite{b9} is
\begin{equation}\label{eq:4.2}
  \begin{aligned}
  \frac{dx_1}{dt}&=a_{12}(x_2x_3-x_1x_4)+a_{13}(x_2x_5-x_1x_6), \\
  \frac{dx_2}{dt}&=-a_{12}(x_2x_3-x_1x_4)-a_{13}(x_2x_5-x_1x_6), \\
  \frac{dx_3}{dt}&=a_{21}(x_4x_1-x_3x_2)+a_{23}(x_4x_5-x_3x_6), \\
  \frac{dx_4}{dt}&=-a_{21}(x_4x_1-x_3x_2)-a_{23}(x_4x_5-x_3x_6), \\
  \frac{dx_5}{dt}&=a_{31}(x_6x_1-x_5x_2)+a_{32}(x_6x_3-x_5x_4), \\
  \frac{dx_6}{dt}&=-a_{31}(x_6x_1-x_5x_2)-a_{32}(x_6x_3-x_5x_4), \\
  \frac{dx_7}{dt}&=0,
  \end{aligned}
\end{equation}
where $a_{ij}\ge 0$; briefly, $\frac{dx}{dt}=W(x)-x$. As in the previous sections, for every $x^{(0)}\in S^6$ the solution with $x(0)=x^{(0)}$ exists, is unique and stays in $S^6$. Indeed, the sum of the coordinates does not change, and the vector field points inward on the faces of $S^6$ (for example, if $x_2=0$, then $\frac{dx_2}{dt}=x_1(a_{12}x_4+a_{13}x_6)\ge 0$). Hence the solution is defined for all $t\ge 0$; we call it the trajectory of $x^{(0)}$. The main problem is to find $\lim\limits_{t\to\infty}x(t)$ for every $x^{(0)}\in S^6$. Since $x_7(t)=x_7^{(0)}$, as in \cite{b4}, we consider $x_7$ as a parameter.

Note that for $x_5=x_6=0$ operator~\eqref{eq:4.1} reduces to the evolution operator of the three-locus system studied in \cite{b3}. Namely, the frequencies $x$, $y$, $u$, $v$, $w$ of the gametes $A_1B_1$, $A_1B_2$, $A_2B_1$, $A_2B_2$, $C_1$ correspond to $x_1$, $x_2$, $x_3$, $x_4$, $x_7$, and the parameters $a$, $b$ correspond to $a_{12}$, $a_{21}$. For $x_5=x_6=x_7=0$ it reduces to the two-locus operator~\eqref{eq:2.1}.

\paragraph{Fixed points.} The right-hand sides of~\eqref{eq:4.2} are equal to $W(x)-x$; therefore, the fixed points of~\eqref{eq:4.2} are the same as the fixed points of $W$ found in \cite{b4}:
\begin{equation}\label{eq:4.3}
  \begin{aligned}
  &\operatorname{Fix}(W)=\{x=(x_1,\dots,x_6,1-x_1-\dots-x_6)\in S^6: \\
  &\quad a_{12}(x_2x_3-x_1x_4)+a_{13}(x_2x_5-x_1x_6)=a_{21}(x_4x_1-x_3x_2)+a_{23}(x_4x_5-x_3x_6) \\
  &\quad =a_{31}(x_6x_1-x_5x_2)+a_{32}(x_6x_3-x_5x_4)=0\}.
  \end{aligned}
\end{equation}

For $x_7\in[0,1]$ and $c=(c_1,c_2)$ with $c_1,c_2\ge 0$, $c_1+c_2\le 1-x_7$, as in \cite{b4}, we define
\[
  I_c(x_7)=\{x\in S^6:\ x_1+x_2=c_1,\ x_3+x_4=c_2,\ x_5+x_6=1-x_7-c_1-c_2\},
\]
and denote $c_3=1-x_7-c_1-c_2$. By~\eqref{eq:4.2} we have
\[
  \frac{d}{dt}(x_1+x_2)=0,\qquad\frac{d}{dt}(x_3+x_4)=0,\qquad\frac{d}{dt}(x_5+x_6)=0,\qquad\frac{dx_7}{dt}=0,
\]
so each set $I_c(x_7)$ is invariant for~\eqref{eq:4.2}. Note also that (see \cite{b4})
\begin{equation}\label{eq:4.4}
  S^6=\bigcup_{x_7\in[0,1]}\ \bigcup_{c=(c_1,c_2):\ c_1+c_2\le 1-x_7} I_c(x_7).
\end{equation}
Therefore, it suffices to study~\eqref{eq:4.2} on each set $I_c$ separately.

\begin{lemma}\label{lem:4.1}
For each $x_7\in[0,1]$ and $c=(c_1,c_2)$ with $c_1+c_2\le 1-x_7$, system~\eqref{eq:4.2} on $I_c(x_7)$ reduces to the linear system
\begin{equation}\label{eq:4.5}
  \begin{aligned}
  \frac{dx_1}{dt}&=-(a_{12}c_2+a_{13}c_3)\,x_1+a_{12}c_1x_3+a_{13}c_1x_5, \\
  \frac{dx_3}{dt}&=a_{21}c_2x_1-(a_{21}c_1+a_{23}c_3)\,x_3+a_{23}c_2x_5, \\
  \frac{dx_5}{dt}&=a_{31}c_3x_1+a_{32}c_3x_3-(a_{31}c_1+a_{32}c_2)\,x_5.
  \end{aligned}
\end{equation}
\end{lemma}

\begin{proof}
On $I_c$ we have $x_2=c_1-x_1$, $x_4=c_2-x_3$, $x_6=c_3-x_5$; hence $x_2x_3-x_1x_4=c_1x_3-c_2x_1$, $x_2x_5-x_1x_6=c_1x_5-c_3x_1$ and $x_4x_5-x_3x_6=c_2x_5-c_3x_3$. Substituting these expressions into~\eqref{eq:4.2}, we get~\eqref{eq:4.5}.
\end{proof}

The right-hand sides of~\eqref{eq:4.5} are the differences $x'_1-x_1$, $x'_3-x_3$, $x'_5-x_5$ for the operator (3) of \cite{b4}. As in \cite{b4}, we set $r_1=x_1$, $r_2=x_3$, $r_3=x_5$ and consider the set
\[
  J_c=\{r=(r_1,r_2,r_3)\in\mathbb{R}^3:\ 0\le r_1\le c_1,\ 0\le r_2\le c_2,\ 0\le r_3\le c_3\}.
\]
Then system~\eqref{eq:4.5} can be written as
\begin{equation}\label{eq:4.6}
  \frac{dr}{dt}=(B_c-I_3)\,r,
\end{equation}
where $r=(r_1,r_2,r_3)^T$, $I_3$ is the $3\times 3$ identity matrix, $B_c$ is the matrix from \cite{b4}, and
\[
  B_c-I_3=\begin{pmatrix}
  -a_{12}c_2-a_{13}c_3 & a_{12}c_1 & a_{13}c_1 \\
  a_{21}c_2 & -a_{21}c_1-a_{23}c_3 & a_{23}c_2 \\
  a_{31}c_3 & a_{32}c_3 & -a_{31}c_1-a_{32}c_2
  \end{pmatrix}.
\]
Thus the dynamics of~\eqref{eq:4.2} on $I_c$ is completely defined by the matrix $B_c$, and from~\eqref{eq:4.4} and Lemma~\ref{lem:4.1} we get the following result.

\begin{proposition}\label{prop:4.1}
System~\eqref{eq:4.2} splits into an uncountable family of independent linear systems of the form~\eqref{eq:4.6}: on each set $I_c(x_7)$ the trajectory is determined only by the matrix $B_c$ corresponding to this set.
\end{proposition}

In the discrete case, $r^{(n+1)}=B_cr^{(n)}$ \cite{b4}. The solution of~\eqref{eq:4.6} with $r(0)=r^{(0)}\in J_c$ is
\begin{equation}\label{eq:4.7}
  r(t)=e^{t(B_c-I_3)}\,r^{(0)},\qquad t\ge 0.
\end{equation}
Therefore, we need to find $\lim\limits_{t\to\infty}e^{t(B_c-I_3)}$ (in the discrete case, $\lim\limits_{n\to\infty}B_c^n$). Let $p=(c_1,c_2,c_3)^T$. It is easy to check that $(B_c-I_3)\,p=0$; for example, for the first row we have $-(a_{12}c_2+a_{13}c_3)c_1+a_{12}c_1c_2\allowbreak+a_{13}c_1c_3=0$. Hence $0$ is an eigenvalue of $B_c-I_3$, and $p$ is a corresponding eigenvector.

For $a_{12}=a_{21}=a_{13}=a_{31}=a$ and $a_{23}=a_{32}=b$ we have
\[
  B_c-I_3=\begin{pmatrix}
  -a+ax_7+ac_1 & ac_1 & ac_1 \\
  ac_2 & -ac_1-b+bx_7+bc_1+bc_2 & bc_2 \\
  a-ac_1-ac_2-ax_7 & b-bx_7-bc_1-bc_2 & -ac_1-bc_2
  \end{pmatrix}.
\]
A direct computation shows that the eigenvalues of $B_c$ are $\lambda_1=1$, $\lambda_2=1-b-ac_1+bc_1+bx_7$ and $\lambda_3=1-a+ax_7$ (see also \cite{b4}); hence the eigenvalues of $B_c-I_3$ are
\begin{equation}\label{eq:4.8}
  \lambda_1-1=0,\qquad\lambda_2-1=-ac_1-b(1-x_7-c_1),\qquad\lambda_3-1=-a(1-x_7).
\end{equation}
For $a,b>0$, $x_7\in[0,1)$ and $c_1+c_2\le 1-x_7$ we have $\lambda_2-1<0$ and $\lambda_3-1<0$, so every trajectory of~\eqref{eq:4.6} converges.

As in \cite{b4}, let $p$ be the right eigenvector of $B_c$ corresponding to the eigenvalue $1$ (i.e., to the eigenvalue $0$ of $B_c-I_3$), and let $q=(q_1,q_2,q_3)^T$ be the left eigenvector with $q^T(B_c-I_3)=0$ and $q^Tp=q_1c_1+q_2c_2+q_3c_3=1$. If all $a_{ij}>0$ and $c_1,c_2,c_3>0$, then such a vector $q$ exists and is unique. For $a_{ij}\in(0,1]$ this is shown in the proof of Lemma~\ref{lem:4.2} (for the discrete case see Lemma~4 of \cite{b4}). In general, it suffices to divide all $a_{ij}$ by the largest of them; this does not change the equation $q^T(B_c-I_3)=0$. The matrix $pq^T$ is called the Perron projection \cite[Ch.~8]{b12}. (In \cite{b4} the vectors $r$, $p$, $q$ are denoted by $u$, $v$, $w$, respectively.)

\begin{lemma}\label{lem:4.2}
Let $a_{ij}\in(0,1]$ and $c_1,c_2,c_3>0$. Then
\[
  \lim\limits_{t\to\infty} e^{t(B_c-I_3)}=pq^T,
\]
i.e., this limit coincides with the Perron projection $\lim\limits_{n\to\infty}B_c^n$ from \cite{b4}.
\end{lemma}

\begin{proof}
For $i\ne j$ the entry of $B_c$ in the $i$-th row and the $j$-th column is $a_{ij}c_i>0$. Since all $a_{ij}\le 1$ and $c_1+c_2+c_3=1-x_7$, the $i$-th diagonal entry of $B_c$ satisfies
\[
  1-\sum_{j\ne i}a_{ij}c_j\ge 1-\sum_{j\ne i}c_j=x_7+c_i>0.
\]
Thus $B_c$ is a positive matrix. Since $(B_c-I_3)p=0$, we have $B_cp=p$, where $p=(c_1,c_2,c_3)^T$ is a positive vector. By the Perron theorem for positive matrices \cite[Ch.~8]{b12}, the number $1$ is the spectral radius and an algebraically simple eigenvalue of $B_c$. Moreover, there is a unique vector $q$ with $q^TB_c=q^T$ and $q^Tp=1$, all coordinates of $q$ are positive, and
\[
  \lim_{n\to\infty}B_c^n=pq^T.
\]
Since $I_3$ and $B_c$ commute, we have
\[
  e^{t(B_c-I_3)}=e^{-t}e^{tB_c}=\sum_{n=0}^{\infty} e^{-t}\frac{t^n}{n!}B_c^n.
\]
The coefficients $e^{-t}\frac{t^n}{n!}$ are positive, their sum is $1$, and each of them tends to $0$ as $t\to\infty$. Therefore, these weighted averages of the convergent sequence $B_c^n$ also converge to $pq^T$. The lemma is proved.
\end{proof}

Under the conditions of Lemma~\ref{lem:4.2}, from~\eqref{eq:4.7} for $r^{(0)}\in J_c$ we get
\begin{equation}\label{eq:4.9}
  \lim\limits_{t\to\infty} r(t)=pq^Tr^{(0)}=\beta\,p,\qquad\beta=q^Tr^{(0)}=q_1r_1^{(0)}+q_2r_2^{(0)}+q_3r_3^{(0)},
\end{equation}
where $\beta$ is the coefficient of the Perron projection in formula (8) of \cite{b4}. Moreover, $\frac{d}{dt}(q^Tr)=q^T(B_c-I_3)\,r=0$, i.e., $q_1x_1+q_2x_3+q_3x_5$ is a first integral of~\eqref{eq:4.2} on $I_c$.

On $I_c$ the fixed points of~\eqref{eq:4.5} are the solutions of $B_cr=r$, i.e., the fixed points of the operator $W_c$ from \cite{b4}:
\[
  \begin{aligned}
  \operatorname{Fix}(W_c)=\Bigl\{&(r_1,c_1-r_1,r_2,c_2-r_2,r_3,c_3-r_3,x_7)\in I_c: \\
  &\sum_{j=1}^3 a_{ij}(c_ir_j-c_jr_i)=0,\ i=1,2,3\Bigr\}.
  \end{aligned}
\]

\begin{lemma}\label{lem:4.3}
The set $\operatorname{Fix}(W_c)$ is an uncountable subset of $I_c$; in particular, it contains the point $(c_1,0,c_2,0,c_3,0,x_7)$. If all $a_{ij}>0$ and $c_1,c_2,c_3>0$, then
\[
  \operatorname{Fix}(W_c)=\{(\gamma c_1,(1-\gamma)c_1,\gamma c_2,(1-\gamma)c_2,\gamma c_3,(1-\gamma)c_3,x_7):\ \gamma\in[0,1]\}.
\]
If all $a_{ij}>0$, then set~\eqref{eq:4.3} has the following simple form:
\[
  \operatorname{Fix}(W)=\{x\in S^6:\ x_1x_4=x_2x_3,\ x_1x_6=x_2x_5,\ x_3x_6=x_4x_5\}.
\]
\end{lemma}

\begin{proof}
Since $(B_c-I_3)p=0$, every point $r=\gamma p\in J_c$, $\gamma\in[0,1]$, is fixed; for $\gamma=1$ we get the point $(c_1,0,c_2,0,c_3,0,x_7)$. Now let all $a_{ij}>0$ and $c_1,c_2,c_3>0$. If we divide all $a_{ij}$ by the same positive number, then the equation $(B_c-I_3)r=0$ does not change, so we can assume that $a_{ij}\in(0,1]$. Every solution $r\in J_c$ of this equation is a constant trajectory. Hence, by Lemma~\ref{lem:4.2}, $r=pq^Tr=\gamma p$ with $\gamma=q^Tr$, and from $r\in J_c$ it follows that $\gamma\in[0,1]$. Therefore, a point $x\in I_c$ is fixed if and only if $x_{2i-1}=\gamma c_i$ and $x_{2i}=(1-\gamma)c_i$, $i=1,2,3$, and this is equivalent to $x_1x_4=x_2x_3$, $x_1x_6=x_2x_5$, $x_3x_6=x_4x_5$. If one of $c_1$, $c_2$, $c_3$ is zero, say $c_3=0$, then $x_5=x_6=0$, and the equalities in~\eqref{eq:4.3} reduce to $x_1x_4=x_2x_3$; if two of them are zero, then all these equalities hold trivially.
\end{proof}

Now, using~\eqref{eq:4.9} and the equalities $x_{2i}(t)=c_i-x_{2i-1}(t)$, $i=1,2,3$, we can find the limits of all trajectories. The main result of this section is the following theorem.

\begin{theorem}\label{thm:4.1}
Let all $a_{ij}>0$. For $x^{(0)}\in S^6$, let $c_1=x_1^{(0)}+x_2^{(0)}$, $c_2=x_3^{(0)}+x_4^{(0)}$, $x_7=x_7^{(0)}$ and $c_3=1-x_7-c_1-c_2$. Then the trajectory of~\eqref{eq:4.2} has the following limit:
\begin{equation}\label{eq:4.10}
  \lim\limits_{t\to\infty} x(t)=(\beta c_1,\ (1-\beta)c_1,\ \beta c_2,\ (1-\beta)c_2,\ \beta c_3,\ (1-\beta)c_3,\ x_7),
\end{equation}
where
\[
  \beta=q_1x_1^{(0)}+q_2x_3^{(0)}+q_3x_5^{(0)}
\]
and $q=(q_1,q_2,q_3)^T$ is the left eigenvector of $B_c-I_3$ normalized by $q^Tp=1$. If all $a_{ij}\le 1$, then this limit coincides with the limit in Theorem~1 of \cite{b4}. In particular, if $a_{ij}=a_{ji}$, then
\[
  \beta=\frac{x_1^{(0)}+x_3^{(0)}+x_5^{(0)}}{1-x_7}.
\]
\end{theorem}

\begin{proof}
The trajectory lies in $I_c(x_7)$, so $x_7(t)=x_7$ and $x_{2i}(t)=c_i-x_{2i-1}(t)$, $i=1,2,3$. Therefore, it suffices to find the limits of the coordinates with odd indices.

If $c_1,c_2,c_3>0$ and all $a_{ij}\le 1$, then equality~\eqref{eq:4.10} follows from~\eqref{eq:4.9}, where $\beta$ is the coefficient in formula (8) of \cite{b4}. If $a_{ij}>1$ for some indices, then we divide all $a_{ij}$ by the largest of them. This only changes the time scale, so neither the limit nor $q$ changes.

Let exactly one of $c_1$, $c_2$, $c_3$ be zero, say $c_3=0$ (the other cases are similar). Then $x_5=x_6=0$, and~\eqref{eq:4.6} reduces to the two-dimensional system
\[
  \frac{d}{dt}\begin{pmatrix}r_1\\ r_2\end{pmatrix}=N\begin{pmatrix}r_1\\ r_2\end{pmatrix},\qquad N=\begin{pmatrix}-a_{12}c_2 & a_{12}c_1\\ a_{21}c_2 & -a_{21}c_1\end{pmatrix}.
\]
The eigenvalues of $N$ are $0$ and $-(a_{12}c_2+a_{21}c_1)<0$. For the eigenvalue $0$ the right eigenvector is $(c_1,c_2)^T$, and the left eigenvector normalized by $q_1c_1+q_2c_2=1$ is $(q_1,q_2)$, where
\[
  q_1=\frac{a_{21}}{a_{21}c_1+a_{12}c_2},\qquad q_2=\frac{a_{12}}{a_{21}c_1+a_{12}c_2}.
\]
These numbers are also the first two coordinates of the vector $q$ defined by $q^T(B_c-I_3)=0$ and $q^Tp=1$. Hence $e^{tN}\to(c_1,c_2)^T(q_1,q_2)$ as $t\to\infty$, and~\eqref{eq:4.10} holds with $\beta=q_1x_1^{(0)}+q_2x_3^{(0)}$. Note that here we used only the inequality $a_{12}c_2+a_{21}c_1>0$. If two of them are zero, say $c_2=c_3=0$, then each term on the right-hand sides of~\eqref{eq:4.2} contains a zero coordinate, so $x^{(0)}$ is a fixed point; it has the form~\eqref{eq:4.10} with $\beta=x_1^{(0)}/c_1=q^Tr^{(0)}$, because in this case $q_1=1/c_1$ and $x_3^{(0)}=x_5^{(0)}=0$. If $c_1=c_2=c_3=0$, i.e., $x_7=1$, then $x^{(0)}=(0,\dots,0,1)$ is a fixed point.

Finally, if $a_{ij}=a_{ji}$, then the sum of the entries of each column of $B_c-I_3$ is zero, i.e., $(1,1,1)(B_c-I_3)=0$; therefore $q=(1,1,1)^T/(1-x_7)$.
\end{proof}

As a corollary of Theorem~\ref{thm:4.1}, we obtain the continuous-time dynamics of the three-locus system of \cite{b3}. Its evolution operator acts on the simplex $S^4$ of distributions of the gametes $A_1B_1$, $A_1B_2$, $A_2B_1$, $A_2B_2$, $C_1$; we denote their frequencies by $x$, $y$, $u$, $v$, $w$ (see \cite[Sec.~2.10]{b5}).

\begin{corollary}\label{cor:4.1}
Let $a,b\ge 0$, $a+b>0$, and consider on $S^4$ the system
\begin{equation}\label{eq:4.11}
  \begin{gathered}
  \frac{dx}{dt}=a(yu-xv),\qquad\frac{dy}{dt}=-a(yu-xv),\\
  \frac{du}{dt}=-b(yu-xv),\qquad\frac{dv}{dt}=b(yu-xv),\qquad\frac{dw}{dt}=0,
  \end{gathered}
\end{equation}
which is the continuous-time analogue of the three-locus operator of \cite{b3}. Let the initial point $(x_0,\allowbreak y_0,\allowbreak u_0,\allowbreak v_0,\allowbreak w_0)$ belong to $S^4$.
\begin{enumerate}[label=\arabic*.]
\item If $(x_0+y_0)(u_0+v_0)=0$, then $(x_0,y_0,u_0,v_0,w_0)$ is a fixed point.

\item If $(x_0+y_0)(u_0+v_0)\ne 0$, then
\[
  \begin{aligned}
  &\lim\limits_{t\to\infty}(x(t),y(t),u(t),v(t),w(t))=(G(x_0,u_0)(x_0+y_0),\ G(y_0,v_0)(x_0+y_0), \\
  &\quad G(x_0,u_0)(u_0+v_0),\ G(y_0,v_0)(u_0+v_0),\ w_0),
  \end{aligned}
\]
where
\[
  G(x,u)=\frac{bx+au}{(u_0+v_0)a+(x_0+y_0)b},
\]
and
\[
  y(t)u(t)-x(t)v(t)=(y_0u_0-x_0v_0)\,e^{\lambda_2t},\qquad\lambda_2=-\bigl(a(u_0+v_0)+b(x_0+y_0)\bigr)<0.
\]
\end{enumerate}
\end{corollary}

\begin{proof}
System~\eqref{eq:4.11} is system~\eqref{eq:4.2} with $x_5=x_6=0$, under the correspondence described after~\eqref{eq:4.2}, where $a=a_{12}$, $b=a_{21}$; thus $c_3=0$, $c_1=x_0+y_0$ and $c_2=u_0+v_0$. If $c_1c_2=0$, then two of $c_1,c_2,c_3$ are zero, and the initial point is fixed (see the proof of Theorem~\ref{thm:4.1}). If $c_1c_2\ne 0$, then the case $c_3=0$ in the proof of Theorem~\ref{thm:4.1}, where we used only the inequality $a_{12}c_2+a_{21}c_1>0$, gives~\eqref{eq:4.10} with
\[
  \beta=\frac{a_{21}x_1^{(0)}+a_{12}x_3^{(0)}}{a_{21}c_1+a_{12}c_2}=G(x_0,u_0).
\]
Since $1-G(x_0,u_0)=G(y_0,v_0)$, this is the limit given in the corollary. Finally, on the invariant set $\{x+y=c_1,\ u+v=c_2,\ w=w_0\}$ we have $yu-xv=c_1u-c_2x$; therefore
\[
  \frac{d}{dt}(yu-xv)=c_1\frac{du}{dt}-c_2\frac{dx}{dt}=-(bc_1+ac_2)(yu-xv)=\lambda_2\,(yu-xv).
\]
\end{proof}

The Jacobian matrix of~\eqref{eq:4.11} in the variables $x$, $y$, $u$, $v$ has rank one, and its eigenvalues are $0$, $0$, $0$ and $-(a(u+v)+b(x+y))$. Hence every fixed point of~\eqref{eq:4.11} is nonhyperbolic; this is natural for a continuum set of fixed points. For the discrete system of \cite{b3} all eigenvalues are shifted by one, so its fixed points are also nonhyperbolic (in \cite{b3} the number $1+\lambda_2$ is denoted by $\lambda_2$).

Biologically, Theorem~\ref{thm:4.1} and Corollary~\ref{cor:4.1} mean that for each $i$
\[
  \frac{x_{2i-1}(t)}{x_{2i-1}(t)+x_{2i}(t)}\to\beta\qquad(t\to\infty),
\]
i.e., the population asymptotically goes to a state of linkage equilibrium \cite{b5}.

\subsection*{Comparison of the results for the discrete-time and continuous-time systems}

System~\eqref{eq:4.6} has the form $\frac{dr}{dt}=(B_c-I_3)\,r$, and the discrete system of \cite{b4} is $r^{(n+1)}=B_cr^{(n)}$, i.e., $r^{(n+1)}-r^{(n)}=(B_c-I_3)\,r^{(n)}$. Thus the change over one generation in the discrete model is the rate of change in the continuous model. Consequently, we have the following.
\begin{enumerate}[label=\arabic*.]
\item The limit points are the same. Both models have the set of fixed points~\eqref{eq:4.3} and the invariant sets $I_c(x_7)$. The first integral $q_1x_1+q_2x_3+q_3x_5$ is also preserved in the discrete model, since $q^TB_c=q^T$. By Lemma~\ref{lem:4.2}, $\lim\limits_{t\to\infty}e^{t(B_c-I_3)}=\lim\limits_{n\to\infty}B_c^n=pq^T$, so in both models the limit is given by the same Perron projection, and limit~\eqref{eq:4.10} is the same as the limit in Theorem~1 of \cite{b4}.

\item The rates of convergence and the conditions on the parameters are different. Each eigenvalue $\lambda$ of $B_c$ corresponds to the eigenvalue $\lambda-1$ of $B_c-I_3$. For example, for $a_{12}=a_{21}=a_{13}=a_{31}=a$, $a_{23}=a_{32}=b$, by~\eqref{eq:4.8} the continuous trajectory converges with the rates $e^{(\lambda_2-1)t}$ and $e^{(\lambda_3-1)t}$, and the discrete one with the rates $|\lambda_2|^n$ and $|\lambda_3|^n$. Moreover, in the discrete model the condition $a_{ij}\le 1$ is necessary (if $a_{12}>1$, then at the point $(0,\varepsilon,1-\varepsilon,0,0,0,0)$ with small $\varepsilon>0$ we have $x'_2=\varepsilon(1-a_{12}+a_{12}\varepsilon)<0$), but in the continuous model any $a_{ij}>0$ is allowed.
\end{enumerate}

\end{document}